\documentclass[11pt,reqno]{amsart}
\usepackage[T1]{fontenc}
\usepackage{lmodern}
\usepackage{amsmath,amssymb,amsthm,mathtools}
\usepackage[margin=1in]{geometry}
\usepackage{microtype}
\usepackage[colorlinks=true,linkcolor=blue,citecolor=blue,urlcolor=blue]{hyperref}

\numberwithin{equation}{section}
\newtheorem{theorem}{Theorem}[section]
\newtheorem{lemma}[theorem]{Lemma}
\newtheorem{proposition}[theorem]{Proposition}
\newtheorem{corollary}[theorem]{Corollary}
\theoremstyle{definition}
\newtheorem{definition}[theorem]{Definition}
\newtheorem{example}[theorem]{Example}

\newcommand{\mm}{\mathfrak m}
\newcommand{\nn}{\mathfrak n}
\newcommand{\Rees}{\mathcal R}
\newcommand{\Fib}{\mathcal F}
\newcommand{\gr}{\operatorname{gr}}
\newcommand{\ini}{\operatorname{in}}
\newcommand{\ord}{\operatorname{ord}}
\newcommand{\hgt}{\operatorname{ht}}
\newcommand{\Tor}{\operatorname{Tor}}
\newcommand{\Spec}{\operatorname{Spec}}

\title[Powers of ideals of maximal minors]{Powers of ideals of maximal minors\\under small perturbations}
\author{Van Duc Trung}
\address{Department of Mathematics, University of Education, Hue University, 34 Le Loi, Hue, Vietnam}
\email{vdtrung@hueuni.edu.vn}
\date{}

\begin{document}
\raggedbottom

\begin{abstract}
Let $I$ be the ideal of maximal minors of an $m\times n$ matrix $L$ of linear forms over a field, and assume that $I$ has the expected height $n-m+1$. We study when the initial ideals of all powers of $I$ are preserved if power series of sufficiently high order are added to the entries of $L$. We show that a single bound on the order suffices for all powers if and only if the ideals of lower minors of $L$ satisfy certain height conditions. In this case, all perturbations of order at least two preserve these initial ideals. Moreover, the special fiber rings of $I$ and of the perturbed ideal are then isomorphic, the Rees algebra of $I$ is isomorphic to an associated graded ring of the Rees algebra of the perturbed ideal, and every reduction of the perturbed ideal gives rise to a reduction of $I$ with the same reduction number. If the conditions fail, there is a fixed power of $I$ whose initial ideal is not preserved by some perturbations of arbitrarily large order. For every $m\ge2$ we give an $m\times(m+1)$ matrix for which the first such power is the $m$th one.
\end{abstract}
\maketitle

\section{Introduction}

The perturbation problem arises from the study of singularities defined by power series. When these series are replaced by their truncations, one would like to know which properties of the singularity are preserved. Under suitable conditions on the singularity and on the perturbation, the local ring itself is preserved up to isomorphism. This was proved by Samuel \cite{Samuel} for hypersurfaces with an isolated singularity, by Hironaka \cite{Hironaka} for reduced equidimensional isolated singularities, and by Cutkosky and Srinivasan \cite{CS93} for reduced equidimensional singularities that need not be isolated. For arbitrary perturbations of high order one cannot expect an isomorphism in general, and one asks instead which invariants are stable.

Let $R$ be a Noetherian local ring with maximal ideal $\mm_R$, and let $f_1,\ldots,f_s\in\mm_R$. One replaces each $f_i$ by $f_i+\varepsilon_i$ with $\varepsilon_i\in\mm_R^N$, and asks which invariants of $R/(f_1,\ldots,f_s)$ remain unchanged when $N$ is large. Srinivas and Trivedi \cite{ST96} studied this question for the Hilbert--Samuel function. They proved its stability for filter-regular sequences whose quotient ring is generalized Cohen--Macaulay, and they asked whether the condition on the quotient is needed. Ma, Quy and Smirnov \cite{MQS} showed that it is not. In fact, they proved that small perturbations preserve the associated graded ring of the quotient with respect to any ideal $J$ such that $(f_1,\ldots,f_s)+J$ is $\mm_R$-primary. Quy and N.~V.~Trung \cite{QT} extended this to an arbitrary ideal $J$, for $J$-filter regular sequences and perturbations by elements of $J^N$. Conversely, they showed that if this stability holds for each of the sequences $f_1,\ldots,f_i$ with $1\le i\le s$, then $f_1,\ldots,f_s$ is a $J$-filter regular sequence. Explicit values of $N$ for which such stability holds were given in \cite{ST97} for Cohen--Macaulay rings, in \cite{QVT} for generalized Cohen--Macaulay rings, and in \cite{QT} for arbitrary local rings.

The stability results above are for ideals generated by filter-regular sequences. In a regular local ring, a regular sequence of length $n$ generates an ideal of height $n$, and this ideal is the ideal of maximal minors of a $1\times n$ matrix. More generally, one can consider the ideal of maximal minors of an $m\times n$ matrix over such a ring, where $m\le n$. Ideals generated by minors of matrices, called determinantal ideals, are classical objects of commutative algebra and algebraic geometry; see the book of Bruns and Vetter \cite{BV}. If the ideal of maximal minors has the expected height $n-m+1$, then the quotient by this ideal is Cohen--Macaulay \cite{EN}, as in the case of a regular sequence. In general, however, the stability results for filter-regular sequences do not apply directly to ideals of maximal minors. Indeed, suppose that $2\le m<n$ and that the ideal of maximal minors has height $n-m+1$, which is less than the dimension of the ring. Then this ideal has a minimal prime $\mathfrak p$ of height $n-m+1$, which is not the maximal ideal. A filter-regular sequence contained in $\mathfrak p$ becomes a regular sequence after localization at $\mathfrak p$, so it has at most $n-m+1$ elements. The number of maximal minors is $\binom{n}{m}$, which is larger. Hence the maximal minors do not form a filter-regular sequence.

If the maximal minors are perturbed independently of each other, the resulting ideal need not be generated by the maximal minors of an $m\times n$ matrix. It is therefore natural to perturb the entries of the matrix instead, so that the perturbed ideal is again of the same type. Cutkosky and Srinivasan \cite[Theorem~5.2]{CS97} considered a matrix $M$ of rank $t$ over a domain which is complete with respect to the ideal $H$ of $t$-minors of $M$. They proved that $M$ can be transformed by invertible row and column operations into any matrix of the same size and of rank at most $t$ that is congruent to $M$ modulo a sufficiently high power of $H$. Greuel and Pham \cite{GP} studied when a matrix of power series is determined, up to left-right equivalence, by a truncation of its entries.

Both results concern the equivalence of the matrices themselves. In this paper, we instead study the associated graded ring of the quotient of $R$ by the ideal of maximal minors, and we do so for all powers of this ideal simultaneously. Recall that if $\mathfrak a$ is an ideal of $R$, then the associated graded ring of $R/\mathfrak a$ with respect to its maximal ideal is the quotient of $\gr_{\mm_R}(R)$ by the initial ideal of $\mathfrak a$, which is generated by the initial forms of the elements of $\mathfrak a$. The problem is therefore to determine when the initial ideals are preserved. A value of $N$ that suffices for one power need not suffice for another. This leads to the following question: \emph{When is there a single $N$ such that every perturbation of the entries of the matrix by elements of $\mm_R^N$ preserves the initial ideals of all powers?} We answer this question for matrices of linear forms.

To state our main result, we fix some notation. Let $k$ be a field and set $S=k[[x_1,\ldots,x_d]]$, with maximal ideal $\mm=(x_1,\ldots,x_d)S$. We identify $\gr_{\mm}S$ with $A=k[x_1,\ldots,x_d]$ by sending the class of $x_i$ in $\mm/\mm^2$ to $x_i$. Let $\nn=(x_1,\ldots,x_d)A$ be the homogeneous maximal ideal of $A$. For $0\ne f\in S$, the order $\ord(f)$ is the largest integer $a$ with $f\in\mm^a$, and the initial form $\ini_{\mm}(f)$ is the image of $f$ in $\mm^a/\mm^{a+1}$, where $a=\ord(f)$. We put $\ord(0)=\infty$. The order of a matrix over $S$ is the smallest order of its entries. For an ideal of $S$ its initial ideal is the homogeneous ideal of $A$ generated by the initial forms of its nonzero elements. For a matrix over a ring $C$, write $I_j^C(-)$ for the ideal of $j$-minors in $C$.

Let $L$ be an $m\times n$ matrix of linear forms in $A$, with $1\le m\le n$, and set $I=I_m^A(L)$. We assume that $I$ has the expected height $n-m+1$, which is the largest possible height of a proper ideal of maximal minors of an $m\times n$ matrix \cite{EN}. For an $m\times n$ matrix $\Delta$ over $S$ put $I_\Delta=I_m^S(L+\Delta)$, and for $r\ge1$ consider the equality
\begin{equation}\label{eq:stability}
                         \ini_{\mm}(I_\Delta^r)=I^r
\end{equation}
of ideals of $A$. If $\Delta=0$, then $I_0=IS$, and \eqref{eq:stability} holds for every $r\ge1$ because $I^r$ is homogeneous. We write $\Delta\in\mm^NS^{m\times n}$ if all entries of $\Delta$ belong to $\mm^N$, that is, if $\Delta$ has order at least $N$. Our main result characterizes, in terms of the heights of the ideals of lower minors, the matrices $L$ for which there is an integer $N\ge2$ such that \eqref{eq:stability} holds for every $r\ge1$ and every $\Delta\in\mm^N S^{m\times n}$. Here $N\ge2$ ensures that the linear part of $L+\Delta$ is $L$.

\begin{theorem}\label{thm:main}
With the notation and assumptions above, the following conditions are equivalent.
\begin{enumerate}
\item There exists $N\ge2$ such that $\ini_{\mm}(I_\Delta^r)=I^r$ for every $r\ge1$ and every $\Delta\in\mm^N S^{m\times n}$.
\item The equality $\ini_{\mm}(I_\Delta^r)=I^r$ holds for every $r\ge1$ and every $\Delta\in\mm^2 S^{m\times n}$.
\item For every $1\le j<m$,
\begin{equation}\label{eq:heights}
 \hgt I_j^A(L)\ \ge\ \min\{d,(m-j+1)(n-m)+1\}.
\end{equation}
\end{enumerate}
If the inequality in \eqref{eq:heights} fails for some $j$ with $1\le j<m$, then there exists $r_0\ge2$ such that for every $N\ge2$ some matrix $\Delta\in\mm^N S^{m\times n}$ with polynomial entries satisfies
\[
                         I^{r_0}\subsetneq\ini_{\mm}(I_\Delta^{r_0}).
\]
\end{theorem}

Thus, for matrices of linear forms, a common threshold for all powers can be taken to be two whenever it exists.

For a fixed $r$, the equality \eqref{eq:stability} implies that $\gr_{\mm}(S/I_\Delta^r)\cong A/I^r$, so it concerns only the quotient $S/I_\Delta^r$. When it holds for all $r$, one can also compare the multiplications between the powers. Consequently, if the equivalent conditions of Theorem~\ref{thm:main} hold and $\Delta\in\mm^2S^{m\times n}$, then there are natural isomorphisms
\[
 \gr_{\mm\Rees_S(I_\Delta)}\Rees_S(I_\Delta)\cong\Rees_A(I)
 \qquad\text{and}\qquad
 \Fib_S(I_\Delta)\cong\Fib_A(I),
\]
where $\Rees$ and $\Fib$ denote the Rees algebra and the special fiber ring (Corollary~\ref{cor:rees}). Reductions can be compared as well. For an ideal $Q\subseteq I_\Delta$, let $J_Q\subseteq I$ be the ideal generated by the homogeneous components of degree $m$ of the elements of $Q$. Then $Q$ is a reduction of $I_\Delta$ if and only if $J_Q$ is a reduction of $I$, and in this case the two reduction numbers are equal (Corollary~\ref{cor:reduction}).

Height bounds similar to \eqref{eq:heights} also appear in problems that do not involve perturbations. Eisenbud and Huneke \cite{EH} used such bounds to study the specialization of Rees algebras. Cooper and Price \cite[Theorem~5.2.2]{CP} used the bounds \eqref{eq:heights} to bound the degrees of the equations of the Rees algebra of an ideal of maximal minors. Bruns, Conca and Varbaro \cite[Theorem~3.7]{BCV} proved that all powers of $I$ have linear resolutions if
\[
 \hgt I_j^A(L)\ \ge\ \min\{\hgt I_1^A(L),(m-j+1)(n-m)+1\}\qquad(2\le j<m).
\]
For $m\ge2$, condition \textup{(iii)} is equivalent to these bounds together with the case $j=1$ of \eqref{eq:heights}. Indeed, $\hgt I_1^A(L)\le d$, and the case $j=1$ says that $\hgt I_1^A(L)$ is equal to $d$ or at least $m(n-m)+1$, so the two minima agree for $2\le j<m$. Hence the equivalent conditions of Theorem~\ref{thm:main} imply that all powers of $I$ have linear resolutions. The converse fails, since the matrices in Examples~\ref{ex:failure} and~\ref{ex:cyclic} satisfy the bounds above but not condition \textup{(iii)}.

We briefly describe the proof of Theorem~\ref{thm:main}. To show that the height bounds are sufficient, we specialize the generic resolutions of Akin, Buchsbaum and Weyman \cite{ABW} and control this specialization away from the origin. For the converse, suppose that one of the bounds fails. Then a dimension count yields an equation of the Rees algebra of $I$, that is, a polynomial relation between the maximal minors of $L$. For certain perturbed matrices, this relation cannot be corrected to a relation between their maximal minors by terms of the order that \eqref{eq:stability} would require. These perturbations can be chosen of arbitrarily large order. The degree of the equation in the variables corresponding to the maximal minors is the exponent $r_0$, and the equality \eqref{eq:stability} fails for these perturbations at $r=r_0$.

Our method also applies to finitely many powers. Proposition~\ref{prop:prescribed} gives height bounds that are sufficient for \eqref{eq:stability} to hold for all $r$ up to a given exponent and all $\Delta\in\mm^2S^{m\times n}$. In Example~\ref{ex:cyclic} we apply it to a family of $m\times(m+1)$ matrices over any field. For these matrices, \eqref{eq:stability} holds for $1\le r\le m-1$ and every perturbation of order at least two, whereas for $r=m$ it fails for some perturbations of arbitrarily large order. For a given $\Delta\in\mm^2S^{m\times n}$, it suffices to verify \eqref{eq:stability} for all $r$ up to a bound that depends only on the equations of the Rees algebra of $I$ (Proposition~\ref{prop:finite-test}). Example~\ref{ex:cyclic} shows that the number of powers one needs to test can grow with the number of rows.

The paper is organized as follows. In Section~\ref{sec:rees-equations} we study initial forms by means of the equations of the Rees algebra. Section~\ref{sec:proof} contains the proof of Theorem~\ref{thm:main}. In Section~\ref{sec:reductions} we deduce the consequences for Rees algebras and reductions, and we give examples.

\section{Initial forms and Rees equations}\label{sec:rees-equations}

In this section we relate the equality \eqref{eq:stability} to the equations of the Rees algebra of $I$. The main results are Lemma~\ref{lem:lift}, which is used to show that the height bounds in Theorem~\ref{thm:main} are necessary, and Lemma~\ref{lem:sat}, which is used to show that they are sufficient. Lemma~\ref{lem:first} treats the case $r=1$.

\subsection{Notation}

We keep the notation and assumptions of the introduction. Let $\Delta$ be an $m\times n$ matrix over $S$ and put $u=\binom{n}{m}$. Let $g_1,\ldots,g_u$ be the maximal minors of $L$, listed in a fixed order, and let $g'_1,\ldots,g'_u$ be the maximal minors of $L+\Delta$, where $g'_i$ is formed from the same columns as $g_i$. The elements $g'_i$ depend on $\Delta$, although this is not visible in the notation. For a vector $\alpha=(\alpha_1,\ldots,\alpha_u)$ of nonnegative integers write $|\alpha|=\alpha_1+\cdots+\alpha_u$, $g^\alpha=g_1^{\alpha_1}\cdots g_u^{\alpha_u}$ and $g'^\alpha=(g'_1)^{\alpha_1}\cdots(g'_u)^{\alpha_u}$. For $r\ge1$ the ideal $I^r$ is generated by the products $g^\alpha$ with $|\alpha|=r$, each of which is a form of degree $mr$. Similarly, $I_\Delta^r$ is generated by the products $g'^\alpha$ with $|\alpha|=r$. We regard $A$ as a subring of $S$. If $f\in S$ is a nonzero element of order $e$, then $\ini_{\mm}(f)$ is also an element of $S$, and $f-\ini_{\mm}(f)\in\mm^{e+1}$.

Write $P=A[T_1,\ldots,T_u]$ and $P_S=S[T_1,\ldots,T_u]$, so that $P\subseteq P_S$, and put $T^\alpha=T_1^{\alpha_1}\cdots T_u^{\alpha_u}$. We always regard the elements of these rings as polynomials in $T_1,\ldots,T_u$, with coefficients in $A$ and in $S$, respectively. We equip $P$ with the bigrading in which each $x_i$ has degree $(1,0)$ and each $T_i$ has degree $(0,1)$. A polynomial in $P_S$ has $T$-degree $r$ if it is homogeneous of degree $r$ in $T_1,\ldots,T_u$. A polynomial in $P$ has coefficient degree $a$ if each of its coefficients is a form of degree $a$ in $A$. As usual, the zero polynomial is homogeneous of every degree. A polynomial in $P$ is bihomogeneous, that is, homogeneous for the bigrading, if and only if it has a coefficient degree and a $T$-degree. It has degree $(a,r)$ if its coefficient degree is $a$ and its $T$-degree is $r$. Every polynomial in $P$ is a unique finite sum of bihomogeneous polynomials of different degrees, called its bihomogeneous components. An ideal of $P$ is bihomogeneous if it is generated by bihomogeneous polynomials or, equivalently, if it contains the bihomogeneous components of each of its elements.

The coefficient order of a nonzero polynomial in $P_S$ is the smallest order of its coefficients. For $a\ge0$ the ideal $\mm^aP_S$ consists of the polynomials whose coefficients all lie in $\mm^a$. For $\Phi\in P_S$ we denote by $\Phi(x,g)$ and $\Phi(x,g')$ the elements of $S$ obtained from $\Phi$ by substituting $g_i$ and $g'_i$, respectively, for $T_i$ for every $i$. Here $x$ stands for the variables $x_1,\ldots,x_d$ that occur in the coefficients.

Let $v$ be a variable. The Rees algebra $\Rees_A(I)=\bigoplus_{r\ge0}I^rv^r$ is the $A$-subalgebra of $A[v]$ generated by $g_1v,\ldots,g_uv$. Put
\[
 K=\ker\bigl(P\longrightarrow A[v],\ T_i\longmapsto g_iv\bigr).
\]
Then $P/K\cong\Rees_A(I)$, and the elements of $K$ are called the equations of the Rees algebra, or Rees equations. A polynomial $F\in P$ of $T$-degree $r$ is mapped to $F(x,g)v^r$, so it belongs to $K$ if and only if $F(x,g)=0$.

We show that $K$ is bihomogeneous. Let $F\in K$, and let $F_{a,r}$ be its bihomogeneous component of degree $(a,r)$. The image of $F_{a,r}$ is $F_{a,r}(x,g)v^r$, where $F_{a,r}(x,g)$ is a form of degree $mr+a$. For different pairs $(a,r)$ the nonzero images have different degrees in $x_1,\ldots,x_d$ or in $v$, so they cannot cancel each other. Since the sum of all images is zero, each of them is zero. Thus $K$ contains all bihomogeneous components of $F$, and so $K$ is bihomogeneous.

Let $X$ be an $m\times n$ matrix of indeterminates over $k$, and let $B=k[X]$ be the polynomial ring in its entries. Let $K_X$ be the kernel of the homomorphism of $B$-algebras $B[T_1,\ldots,T_u]\to B[v]$ that sends $T_i$ to the product of $v$ and the maximal minor of $X$ formed from the same columns as $g_i$. Bihomogeneous polynomials and ideals in $B[T_1,\ldots,T_u]$ are defined as in $P$, where the coefficient degree is now the degree in the entries of $X$. The maximal minors of $X$ are forms of degree $m$ in the entries of $X$, so the argument given for $K$ also shows that $K_X$ is bihomogeneous. For $H\in B[T_1,\ldots,T_u]$ we denote by $H(L,T)\in P$ and $H(L+\Delta,T)\in P_S$ the polynomials obtained by substituting the entries of $L$ and of $L+\Delta$, respectively, for the entries of $X$. We regard $A$ as a graded $B$-algebra through the substitution $X\mapsto L$.

Let $E$ be the ideal of $P$ generated by the polynomials $H(L,T)$ with $H\in K_X$. Since the entries of $L$ are linear forms, $H(L,T)$ is bihomogeneous of the same degree as $H$ whenever $H$ is bihomogeneous. As $K_X$ is generated by bihomogeneous polynomials, $E$ is bihomogeneous. The substitution $X\mapsto L$ sends the maximal minors of $X$ to those of $L$, so $H(L,T)\in K$ for every $H\in K_X$. Hence $E\subseteq K$.

This inclusion can be strict, as the following example shows.

\begin{example}\label{ex:strict}
Let
\[
 L=\begin{pmatrix}x&y&0\\0&x&y\end{pmatrix}
\]
over $A=k[x,y,z]$, with $g_1=x^2$, $g_2=xy$ and $g_3=y^2$. Let $X_{11},X_{12},X_{13}$ be the entries of the first row of $X$. The polynomial $H=X_{11}T_3-X_{12}T_2+X_{13}T_1$ belongs to $K_X$, as one sees by expanding the determinant of the matrix obtained from $X$ by repeating its first row. Hence $H(L,T)=xT_3-yT_2$ belongs to $E$. The polynomial $T_2^2-T_1T_3$ belongs to $K$ because $g_2^2=g_1g_3$. It does not belong to $E$. Indeed, the maximal minors of $X$ are algebraically independent over $k$, so every nonzero bihomogeneous element of $K_X$ has positive coefficient degree. The same then holds for $E$, whereas $T_2^2-T_1T_3$ has coefficient degree $0$.

The polynomials $xT_3-yT_2\in E$ and $T_2^2-T_1T_3\in K\setminus E$ behave differently under perturbations. Let $N\ge2$, and replace the entry $0$ in the upper right corner of $L$ by $z^N$. The maximal minors become $x^2$, $xy$ and $y^2-xz^N$. The polynomial $xT_3-yT_2$ no longer vanishes at them, but $xT_3-yT_2+z^NT_1$ does, since it is obtained from $H$ by substituting the entries of the new matrix for those of $X$. The polynomial $T_2^2-T_1T_3$ takes the value $x^3z^N$, and it cannot be corrected in this way by adding terms of $T$-degree $2$ with coefficients in $\mm$. Indeed, the only monomial dividing $x^3z^N$ that occurs in a product of two of the new minors is $x^3z^N$ itself, so $x^3z^N$ does not occur in a combination of such products with coefficients in $\mm$. The value $x^3z^N$ belongs to the square of the ideal generated by the new minors, but not to $I^2=(x,y)^4$. Hence the equality \eqref{eq:stability} fails for $r=2$.
\end{example}

Polynomials such as $xT_3-yT_2+z^NT_1$ in Example~\ref{ex:strict} are called lifts (Definition~\ref{def:lift}), and the proof of Theorem~\ref{thm:main} depends on which elements of $K$ have lifts.

\subsection{Comparison of the two sets of minors}

Let $q\ge1$ and $\Delta\in\mm^{q+1}S^{m\times n}$. By multilinearity in the rows, a maximal minor of $L+\Delta$ is the sum of all determinants obtained by taking each row either from $L$ or from $\Delta$, with the same columns. If all rows are taken from $L$, the determinant is the corresponding minor of $L$. Every other determinant is, up to signs, a sum of products of $m$ entries. In each product at least one entry comes from $\Delta$ and has order at least $q+1$, while the others have order at least $1$. Such a product has order at least $(m-1)+(q+1)=m+q$. Hence
\begin{equation}\label{eq:minor-difference}
                    g'_i-g_i\in\mm^{m+q}\qquad(1\le i\le u).
\end{equation}
Since $g_i\in\mm^m$, we also have $g'_i\in\mm^m$. Let $r\ge1$ and $|\alpha|=r$, and pass from $g^\alpha$ to $g'^\alpha$ by replacing the factors $g_i$ by $g'_i$ one at a time. Each replacement changes the product by an element that is the product of some $g'_i-g_i\in\mm^{m+q}$ and $r-1$ factors in $\mm^m$. Hence $g'^\alpha-g^\alpha\in\mm^{mr+q}$. Now let $a\ge0$, and let $\Phi\in\mm^aP_S$ have $T$-degree $r$. Multiplying the differences $g'^\alpha-g^\alpha$ by the coefficients of $\Phi$ and adding, we obtain
\begin{equation}\label{eq:congruence}
                    \Phi(x,g')\equiv \Phi(x,g)\pmod{\mm^{mr+a+q}}.
\end{equation}

Suppose now that $\Delta\in\mm^2S^{m\times n}$, so that \eqref{eq:minor-difference} and \eqref{eq:congruence} hold with $q=1$. If $|\alpha|=r$ and $g^\alpha\ne0$, then $g^\alpha$ is a form of degree $mr$ and $g'^\alpha-g^\alpha\in\mm^{mr+1}$. Therefore $\ini_{\mm}(g'^\alpha)=g^\alpha$. Since $I^r$ is generated by the nonzero products $g^\alpha$ with $|\alpha|=r$, we obtain
\begin{equation}\label{eq:easy-inclusion}
                    I^r\subseteq\ini_{\mm}(I_\Delta^r)\qquad(r\ge1).
\end{equation}

\subsection{Lifting relations}

\begin{lemma}\label{lem:lift}
Let $q\ge1$, $r\ge1$ and $\Delta\in\mm^{q+1}S^{m\times n}$. Let $F\in K$ be bihomogeneous of degree $(a,r)$. If $\ini_{\mm}(I_\Delta^r)=I^r$, then there exists $G\in P_S$ of $T$-degree $r$ such that
\[
                   G(x,g')=0\qquad\text{and}\qquad G-F\in\mm^{a+q}P_S.
\]
\end{lemma}

\begin{proof}
We construct by induction bihomogeneous polynomials $C_0,C_1,\ldots$ in $P$ such that $C_l$ has degree $(a+q+l,r)$ and such that the polynomials $G_l=F-C_0-\cdots-C_{l-1}$, with $G_0=F$, satisfy
\[
            G_l(x,g')\in\mm^{mr+a+q+l}\qquad(l\ge0).
\]
The polynomial $G$ will be the limit of the polynomials $G_l$.

Since $F\in K$, we have $F(x,g)=0$, and \eqref{eq:congruence} gives $G_0(x,g')=F(x,g')\in\mm^{mr+a+q}$. This is the required property for $l=0$. Now let $l\ge0$, suppose that $C_0,\ldots,C_{l-1}$ have been constructed, and put $e=G_l(x,g')$. Then $e\in\mm^{mr+a+q+l}$ by the induction hypothesis, and $e\in I_\Delta^r$ because $G_l$ has $T$-degree $r$. If $e\in\mm^{mr+a+q+l+1}$, take $C_l=0$. Then $G_{l+1}=G_l$ has the required property. Otherwise $\ini_{\mm}(e)$ is a form of degree $mr+a+q+l$ in $\ini_{\mm}(I_\Delta^r)=I^r$. Since $I^r$ is generated by the products $g^\alpha$ with $|\alpha|=r$, which are forms of degree $mr$, we obtain by comparing the components of degree $mr+a+q+l$ that
\[
             \ini_{\mm}(e)=\sum_{|\alpha|=r}c_\alpha g^\alpha,
\]
where each $c_\alpha\in A$ is a form of degree $a+q+l$. Put $C_l=\sum_{|\alpha|=r}c_\alpha T^\alpha$. Then $C_l(x,g)=\ini_{\mm}(e)$, and \eqref{eq:congruence}, applied to $C_l\in\mm^{a+q+l}P_S$, gives $C_l(x,g')-\ini_{\mm}(e)\in\mm^{mr+a+2q+l}$. We also have $e-\ini_{\mm}(e)\in\mm^{mr+a+q+l+1}$. Since $q\ge1$, it follows that
\[
 G_{l+1}(x,g')=e-C_l(x,g')=\bigl(e-\ini_{\mm}(e)\bigr)-\bigl(C_l(x,g')-\ini_{\mm}(e)\bigr)\in\mm^{mr+a+q+l+1}.
\]
This completes the induction.

We now define $G$. There are only finitely many monomials $T^\alpha$ with $|\alpha|=r$, and the coefficients of $C_l$ lie in $\mm^{a+q+l}$. Since $S$ is complete, for each $\alpha$ the coefficients of $T^\alpha$ in $C_0,C_1,\ldots$ form a convergent series with sum in $\mm^{a+q}$. Hence $G=F-\sum_{l\ge0}C_l$ is a well-defined polynomial in $P_S$ of $T$-degree $r$, and $G-F\in\mm^{a+q}P_S$. It remains to show that $G(x,g')=0$. Let $l\ge0$. The polynomial $G-G_l=-\sum_{j\ge l}C_j$ has $T$-degree $r$ and lies in $\mm^{a+q+l}P_S$. Since $g'_i\in\mm^m$ for every $i$, we get $G(x,g')-G_l(x,g')\in\mm^{mr+a+q+l}$. As $G_l(x,g')$ lies in the same power of $\mm$, so does $G(x,g')$. This holds for every $l\ge0$, and therefore $G(x,g')=0$ by Krull's intersection theorem.
\end{proof}

\begin{definition}\label{def:lift}
Let $\Delta\in\mm^2S^{m\times n}$, and let $F\in K$ be bihomogeneous of degree $(a,r)$. A \emph{lift} of $F$ with respect to $\Delta$ is a polynomial $G\in P_S$ of $T$-degree $r$ such that
\[
                   G(x,g')=0\qquad\text{and}\qquad G-F\in\mm^{a+1}P_S.
\]
When $\Delta$ is fixed, we simply speak of a lift of $F$.
\end{definition}

Lemma~\ref{lem:lift} with $q=1$ says that $F$ has a lift with respect to $\Delta$ whenever $\ini_{\mm}(I_\Delta^r)=I^r$. The next lemma shows that the bihomogeneous elements of $E$ have lifts without this assumption.

\begin{lemma}\label{lem:universal-lift}
Let $\Delta\in\mm^2S^{m\times n}$. Every bihomogeneous element of $E$ has a lift with respect to $\Delta$.
\end{lemma}

\begin{proof}
Let $F\in E$ be bihomogeneous of degree $(a,r)$. Recall that $E$ is generated by the polynomials $H(L,T)$ with $H\in K_X$. Since $K_X$ is generated by bihomogeneous polynomials, $F$ is a finite sum of products of elements of $P$ with polynomials $H_l(L,T)$, where $H_l\in K_X$ is bihomogeneous, say of degree $(a_l,r_l)$. The polynomial $H_l(L,T)$ is bihomogeneous of the same degree. Comparing the components of degree $(a,r)$, we can therefore write
\[
                    F=\sum_l c_l\,H_l(L,T),
\]
where $c_l\in P$ is bihomogeneous of degree $(a-a_l,r-r_l)$, and $c_l=0$ if $a-a_l$ or $r-r_l$ is negative. Put
\[
                    G=\sum_l c_l\,H_l(L+\Delta,T)\in P_S.
\]
This polynomial has $T$-degree $r$. We show that it is a lift of $F$.

We first prove that $G(x,g')=0$. Since $H_l\in K_X$, the polynomial $H_l$ becomes zero when each $T_i$ is replaced by the corresponding maximal minor of $X$. The homomorphism of $k$-algebras $B\to S$ that sends $X$ to $L+\Delta$ sends these minors to $g'_1,\ldots,g'_u$. Hence $H_l(L+\Delta,T)$ becomes zero when each $T_i$ is replaced by $g'_i$. This holds for every $l$, so $G(x,g')=0$.

It remains to prove that $G-F\in\mm^{a+1}P_S$. Consider a monomial of degree $a_l$ in the entries of $X$, and compare the two elements of $S$ obtained from it by substituting $L+\Delta$ for $X$ and by substituting $L$ for $X$. Each entry of $L+\Delta$ is the sum of an entry of $L$ and an entry of $\Delta$. Expanding the product, we see that the difference of these two elements is a sum of products of $a_l$ factors, each of which is an entry of $L$ or of $\Delta$, and at least one of which is an entry of $\Delta$. The entries of $L$ have order at least $1$ and those of $\Delta$ have order at least $2$, so the difference lies in $\mm^{a_l+1}$. The coefficients of $H_l$ are linear combinations over $k$ of such monomials. Hence $H_l(L+\Delta,T)-H_l(L,T)\in\mm^{a_l+1}P_S$. The coefficients of $c_l$ are forms of degree $a-a_l$. Multiplying by $c_l$ and adding over all $l$, we obtain $G-F\in\mm^{a+1}P_S$.
\end{proof}

\begin{lemma}\label{lem:cancel}
Let $r\ge1$, $c\ge0$ and $\Delta\in\mm^2S^{m\times n}$. Suppose that every bihomogeneous element of $K$ of degree $(a,r)$ with $a\ge c$ has a lift with respect to $\Delta$. Let $0\ne f\in I_\Delta^r$, and suppose that $f=\Phi(x,g')$ for some $\Phi\in\mm^cP_S$ of $T$-degree $r$. Then $\ini_{\mm}(f)\in I^r$.
\end{lemma}

\begin{proof}
Since $f\ne0$, we have $\Phi\ne0$. Let $a$ be the coefficient order of $\Phi$, so that $a\ge c$. Let $\Phi_0\in P$ be the polynomial obtained from $\Phi$ by replacing each coefficient by its homogeneous component of degree $a$. Then $\Phi_0$ is bihomogeneous of degree $(a,r)$, and $\Phi-\Phi_0\in\mm^{a+1}P_S$. We have
\begin{equation}\label{eq:leading}
        f=\Phi(x,g')\equiv \Phi(x,g)\equiv \Phi_0(x,g)\pmod{\mm^{mr+a+1}}.
\end{equation}
The first congruence is \eqref{eq:congruence} with $q=1$, and the second holds because $\Phi-\Phi_0\in\mm^{a+1}P_S$ has $T$-degree $r$ and $g_i\in\mm^m$ for every $i$. The element $\Phi_0(x,g)$ is a form of degree $mr+a$. In particular $\ord(f)\ge mr+a$.

If $\ord(f)=mr+a$, then \eqref{eq:leading} shows that $\Phi_0(x,g)$ is not zero and that $\ini_{\mm}(f)=\Phi_0(x,g)$. Since $\Phi_0\in P$ has $T$-degree $r$, this element belongs to $I^r$, and the lemma is proved in this case.

Suppose now that $\ord(f)>mr+a$. We construct a polynomial $\Phi'\in\mm^cP_S$ of $T$-degree $r$ such that $f=\Phi'(x,g')$ and such that the coefficient order of $\Phi'$ is larger than $a$. By \eqref{eq:leading} we have $\Phi_0(x,g)\in\mm^{mr+a+1}$. Since $\Phi_0(x,g)$ is a form of degree $mr+a$, it must be zero, and so $\Phi_0\in K$. As $a\ge c$, the polynomial $\Phi_0$ has a lift $G$. Put $\Phi'=\Phi-G$. This polynomial has $T$-degree $r$, and $\Phi'(x,g')=f$ because $G(x,g')=0$. Since $f\ne0$, it follows that $\Phi'\ne0$. Moreover $\Phi'=(\Phi-\Phi_0)-(G-\Phi_0)\in\mm^{a+1}P_S$. Hence the coefficient order of $\Phi'$ is at least $a+1$, and $\Phi'\in\mm^cP_S$ because $a+1>c$.

We replace $\Phi$ by $\Phi'$ and repeat this construction as long as the coefficient order $a$ of the current polynomial satisfies $\ord(f)>mr+a$. The coefficient order increases at each step and is never larger than $\ord(f)-mr$, so the procedure stops after finitely many steps. We then have $\ord(f)=mr+a$, and the first case gives $\ini_{\mm}(f)\in I^r$.
\end{proof}

\subsection{Consequences for the initial ideals}

For $r\ge1$ put $(I^r:\nn^\infty)=\bigcup_{i\ge0}(I^r:\nn^i)$. The local cohomology module $H^0_{\nn}(A/I^r)$ is $(I^r:\nn^\infty)/I^r$. Since $K$ and $E$ are bihomogeneous, for every $r$ the component of $K/E$ of $T$-degree $r$ is an $A$-module, graded by the coefficient degree.
\begin{lemma}\label{lem:sat}
Let $r\ge1$. If the component of $K/E$ of $T$-degree $r$ vanishes after localization at every $\mathfrak p\in\Spec A$ other than $\nn$, then for every $\Delta\in\mm^2S^{m\times n}$,
\begin{equation}\label{eq:sat}
           \ini_{\mm}(I_\Delta^r)\subseteq (I^r:\nn^\infty).
\end{equation}
If, in addition, $H^0_{\nn}(A/I^r)$ vanishes in all degrees at least $mr+1$, then $\ini_{\mm}(I_\Delta^r)=I^r$ for every $\Delta\in\mm^2S^{m\times n}$.
\end{lemma}

\begin{proof}
Fix $\Delta\in\mm^2S^{m\times n}$. To prove \eqref{eq:sat}, we first show that all bihomogeneous elements of $K$ of $T$-degree $r$ and sufficiently large coefficient degree have lifts. Let $M$ be the component of $K/E$ of $T$-degree $r$. The component of $P$ of $T$-degree $r$ is a free $A$-module of finite rank. Since $A$ is Noetherian, the component of $K$ of $T$-degree $r$ is finitely generated, and so is its quotient $M$. By hypothesis the support of $M$ is contained in $\{\nn\}$. Hence the graded module $M$ has finite length and vanishes in all sufficiently large degrees. We can therefore choose $c\ge0$ such that every bihomogeneous element of $K$ of degree $(a,r)$ with $a\ge c$ belongs to $E$. By Lemma~\ref{lem:universal-lift} all these elements have lifts, so the assumption on lifts in Lemma~\ref{lem:cancel} is satisfied for this $c$.

Let $0\ne f\in I_\Delta^r$ and write $f=\Phi(x,g')$, where $\Phi\in P_S$ has $T$-degree $r$. For $1\le i\le d$ the polynomial $x_i^c\Phi\in\mm^cP_S$ has $T$-degree $r$, and substituting $g'_1,\ldots,g'_u$ for $T_1,\ldots,T_u$ in it gives $x_i^cf$. Lemma~\ref{lem:cancel} therefore gives $\ini_{\mm}(x_i^cf)\in I^r$. Since $A$ is a domain, the initial form of a product is the product of the initial forms. Thus $x_i^c\ini_{\mm}(f)=\ini_{\mm}(x_i^cf)\in I^r$ for every $i$. Every monomial of degree $dc+1$ in $x_1,\ldots,x_d$ is divisible by $x_i^c$ for some $i$, so $\nn^{dc+1}\ini_{\mm}(f)\subseteq I^r$, that is, $\ini_{\mm}(f)\in(I^r:\nn^\infty)$. Since $\ini_{\mm}(I_\Delta^r)$ is generated by the initial forms of the nonzero elements of $I_\Delta^r$, \eqref{eq:sat} follows.

Now assume in addition that $H^0_{\nn}(A/I^r)=(I^r:\nn^\infty)/I^r$ vanishes in all degrees at least $mr+1$, and put $J=\ini_{\mm}(I_\Delta^r)$. We show that $J$ and $I^r$ have the same component in every degree. In degrees at least $mr+1$ the ideals $I^r$ and $(I^r:\nn^\infty)$ have the same components by assumption. Since $I^r\subseteq J\subseteq(I^r:\nn^\infty)$ by \eqref{eq:easy-inclusion} and \eqref{eq:sat}, the ideals $J$ and $I^r$ have the same components in these degrees. In degrees less than $mr$ both $J$ and $I^r$ are zero, because $I_\Delta^r\subseteq\mm^{mr}$ and $I^r$ is generated in degree $mr$.

It remains to consider degree $mr$. Since $I^r\subseteq J$, we only have to show that $J_{mr}\subseteq I^r$. The ideal $J$ is generated by the initial forms of the nonzero elements of $I_\Delta^r$, and these forms have degree at least $mr$. Hence $J_{mr}$ is spanned over $k$ by the initial forms of the elements of $I_\Delta^r$ of order $mr$. Let $f=\sum_{|\alpha|=r}s_\alpha g'^\alpha$ be such an element, where $s_\alpha\in S$, and let $s_\alpha(0)\in k$ be the constant term of $s_\alpha$. Since $s_\alpha-s_\alpha(0)\in\mm$, $g'^\alpha\in\mm^{mr}$ and $g'^\alpha-g^\alpha\in\mm^{mr+1}$, we have
\[
 s_\alpha g'^\alpha-s_\alpha(0)g^\alpha=\bigl(s_\alpha-s_\alpha(0)\bigr)g'^\alpha+s_\alpha(0)\bigl(g'^\alpha-g^\alpha\bigr)\in\mm^{mr+1}.
\]
Adding over all $\alpha$ with $|\alpha|=r$, we get
\[
 f\equiv\sum_{|\alpha|=r}s_\alpha(0)g^\alpha\pmod{\mm^{mr+1}}.
\]
The right-hand side is a form of degree $mr$, and $f$ has order $mr$. Therefore $\ini_{\mm}(f)=\sum_{|\alpha|=r}s_\alpha(0)g^\alpha\in I^r$. This proves $J_{mr}\subseteq I^r$, and hence $J=I^r$.
\end{proof}

\begin{lemma}\label{lem:first}
For every $\Delta\in\mm^2S^{m\times n}$ we have $\ini_{\mm}(I_\Delta)=I$.
\end{lemma}

\begin{proof}
We first show that every element of $K$ of $T$-degree one belongs to $E$. Such an element has the form $\sum_if_iT_i$ with $f_i\in A$ and $\sum_if_ig_i=0$, so the vector $(f_1,\ldots,f_u)$ is a syzygy of $g_1,\ldots,g_u$. If $m=n$, then $u=1$, and $g_1=\det L$ is not zero because $\hgt I=1$. Since $A$ is a domain, $f_1g_1=0$ implies $f_1=0$, so the only such element is zero. Suppose $m<n$. Since $A$ is Cohen--Macaulay and $\hgt I=n-m+1$, the Eagon--Northcott complex of $L$ is a free resolution of $A/I$ \cite{EN}. Its first differential is given by the maximal minors $g_1,\ldots,g_u$, so the columns of the matrix of its second differential generate the syzygies of $g_1,\ldots,g_u$. The Eagon--Northcott complex of $L$ is obtained from that of $X$ by the substitution $X\mapsto L$. The columns of the matrix of the second differential for $X$ are syzygies of the maximal minors of $X$, and thus they give elements of $K_X$ of $T$-degree one. Consequently $\sum_if_iT_i$ is a linear combination over $A$ of polynomials $H(L,T)$ with $H\in K_X$, and so it belongs to $E$.

Now let $\Delta\in\mm^2S^{m\times n}$ and let $0\ne f\in I_\Delta$. By the first part of the proof and Lemma~\ref{lem:universal-lift}, every bihomogeneous element of $K$ of $T$-degree one has a lift. Writing $f=\sum_is_ig'_i$ with $s_i\in S$, we have $f=\Phi(x,g')$ for $\Phi=\sum_is_iT_i$. Lemma~\ref{lem:cancel} with $r=1$ and $c=0$ gives $\ini_{\mm}(f)\in I$. Hence $\ini_{\mm}(I_\Delta)\subseteq I$. The other inclusion is \eqref{eq:easy-inclusion} with $r=1$.
\end{proof}

\section{Proof of the main theorem}\label{sec:proof}

\subsection{Stability through a prescribed power}

In the proof of Proposition~\ref{prop:prescribed} we use the following result of Peskine and Szpiro \cite[Corollary~1.9]{PS}, which is a consequence of their acyclicity lemma.

\begin{lemma}\label{lem:acyclic}
Let $R$ be a Noetherian local ring, let $\ell\ge1$, and let
\[
   0\to N_\ell\to\cdots\to N_1\to N_0\to0
\]
be a complex of finitely generated free $R$-modules. If $\operatorname{depth}R\ge\ell$ and the homology in every positive degree has finite length, then the homology in every positive degree is zero.
\end{lemma}

\begin{proposition}\label{prop:prescribed}
Fix $b\ge1$. Assume that for every $1\le j<m$,
\begin{equation}\label{eq:fixedheights}
 \hgt I_j^A(L)\ \ge\ \min\bigl\{d,\ 1+(n-m)\min\{b,m-j+1\}\bigr\}.
\end{equation}
Then $\ini_{\mm}(I_\Delta^r)=I^r$ for every $1\le r\le b$ and every $\Delta\in\mm^2 S^{m\times n}$.
\end{proposition}

\begin{proof}
Recall that $X$ is an $m\times n$ matrix of indeterminates over $k$ and that $B=k[X]$. As before, we regard $A=k[x_1,\ldots,x_d]$ as a $B$-algebra through the substitution $X\mapsto L$. Fix $1\le r\le b$ and put $I_X=I_m^B(X)$. The proof has three steps. Step~1 concerns the modules $\Tor_i^B(B/I_X^r,A)$ with $i>0$. In Steps~2 and~3 we use it to verify the two hypotheses of Lemma~\ref{lem:sat}.

\medskip
\noindent\emph{Step 1.} We show that for every $i>0$ the support of $\Tor_i^B(B/I_X^r,A)$ is contained in $\{\nn\}$. Let $\Sigma\subseteq\Spec A$ be the union of these supports. Since $B$ is a polynomial ring, only finitely many of the modules are nonzero, and all are finitely generated over $A$, so $\Sigma$ is closed. Suppose that $\Sigma$ contains a prime different from $\nn$. This prime contains a minimal element $\mathfrak p$ of $\Sigma$, and $\mathfrak p\ne\nn$ because $\nn$ is a maximal ideal. By minimality no prime strictly contained in $\mathfrak p$ lies in $\Sigma$. Hence $\Tor_i^B(B/I_X^r,A)_{\mathfrak p}$ has finite length over $A_{\mathfrak p}$ for every $i>0$. Moreover, at least one of these modules is nonzero.

Let $\mathfrak q$ be the preimage of $\mathfrak p$ in $B$, and let $s$ be the rank of $L$ over the residue field of $A_{\mathfrak p}$. Localization gives
\begin{equation}\label{eq:tor-local}
      \Tor_i^B(B/I_X^r,A)_{\mathfrak p}\cong\Tor_i^{B_{\mathfrak q}}\bigl((B/I_X^r)_{\mathfrak q},A_{\mathfrak p}\bigr).
\end{equation}
If $s=m$, some maximal minor of $L$ is not in $\mathfrak p$, so the corresponding minor of $X$ is not in $\mathfrak q$. Then $(B/I_X^r)_{\mathfrak q}=0$ and all the modules in \eqref{eq:tor-local} vanish, a contradiction. Hence $s<m$, and all $(s+1)$-minors of $L$ lie in $\mathfrak p$, that is, $I_{s+1}^A(L)\subseteq\mathfrak p$.

We first establish the bound
\begin{equation}\label{eq:depthbound}
 \operatorname{depth} A_{\mathfrak p}=\hgt\mathfrak p\ \ge\ 1+(n-m)\min\{r,m-s\}.
\end{equation}
The equality holds because $A$ is Cohen--Macaulay. If $s+1=m$, the right-hand side is $1+(n-m)$, and the inequality follows from $\hgt\mathfrak p\ge\hgt I=n-m+1$. Suppose $s+1<m$. We apply \eqref{eq:fixedheights} with $j=s+1$, for which $m-j+1=m-s$. If the minimum there equals its second term, then
\[
   \hgt\mathfrak p\ge\hgt I_{s+1}^A(L)\ge1+(n-m)\min\{b,m-s\}\ge1+(n-m)\min\{r,m-s\},
\]
since $r\le b$. Otherwise the minimum equals $d$ and $\hgt I_{s+1}^A(L)=d$. The minimal primes of this homogeneous ideal are homogeneous. They have height at least $d$, so they are maximal ideals. The only homogeneous maximal ideal of $A$ is $\nn$, so $\nn$ is the only prime containing $I_{s+1}^A(L)$. This contradicts $I_{s+1}^A(L)\subseteq\mathfrak p\ne\nn$, so the second case does not occur.

Next we construct a free resolution of $(B/I_X^r)_{\mathfrak q}$ over $B_{\mathfrak q}$ of length at most
\[
                         \ell=1+(n-m)\min\{r,m-s\}.
\]
Suppose first that $s=0$. By Akin, Buchsbaum and Weyman \cite[Theorem~5.4]{ABW}, the ideal $I_X^r$ has a free resolution over $B$ of length at most $(n-m)\min\{r,m\}$; see \cite[Theorem~3.1 and Remark~3.2]{BCV} for the length. Hence $B/I_X^r$ has a free resolution of length at most $\ell$, and localizing it at $\mathfrak q$ gives the required resolution.

Suppose now that $s>0$. Some $s$-minor of $L$ is not in $\mathfrak p$, so the corresponding $s$-minor of $X$ is not in $\mathfrak q$. Permuting rows and columns, which does not change $I_X$, we may write
\[
        X=\begin{pmatrix}U&V\\ C&D\end{pmatrix},\qquad \det U\notin\mathfrak q,
\]
with $U$ of size $s\times s$. Let $B'=B[(\det U)^{-1}]$ and $D'=D-CU^{-1}V$, a matrix of size $(m-s)\times(n-s)$ over $B'$. We claim that
\begin{equation}\label{eq:smaller-minors}
                    I_XB'=I_{m-s}^{B'}(D').
\end{equation}
We have
\[
 \begin{pmatrix}1&0\\ -CU^{-1}&1\end{pmatrix}
 \begin{pmatrix}U&V\\ C&D\end{pmatrix}
 \begin{pmatrix}1&-U^{-1}V\\ 0&1\end{pmatrix}
 =\begin{pmatrix}U&0\\ 0&D'\end{pmatrix}.
\]
The outer factors on the left are invertible over $B'$, so $I_XB'$ is the ideal of maximal minors of the matrix on the right. Consider a maximal minor of this matrix. If it does not involve all of the first $s$ columns, then it is zero, because the first $s$ rows of the corresponding submatrix have nonzero entries in fewer than $s$ columns. Otherwise it is $\det U$ times an $(m-s)$-minor of $D'$, and every $(m-s)$-minor of $D'$ occurs in this way. As $\det U$ is a unit in $B'$, this proves \eqref{eq:smaller-minors}.

Since $D=D'+CU^{-1}V$, the entries of $U,V,C,D'$ are again algebraically independent over $k$, and $B'=k[U,V,C,D'][(\det U)^{-1}]$. Thus $D'$ is an $(m-s)\times(n-s)$ matrix of indeterminates over $k$, and $B'$ is a localization of a polynomial ring over $k[D']$, so it is flat over $k[D']$. Moreover, $B_{\mathfrak q}$ is a localization of $B'$, because $\det U\notin\mathfrak q$. By the results cited in the case $s=0$, applied to $D'$, the $r$th power of the ideal of maximal minors of $D'$ in $k[D']$ has a free resolution of length at most $(n-m)\min\{r,m-s\}$. Hence the quotient of $k[D']$ by this power has a free resolution of length at most $\ell$. By \eqref{eq:smaller-minors}, this power generates $I_X^rB'$ in $B'$. Hence extending the resolution to $B'$ and localizing to $B_{\mathfrak q}$ gives the required resolution of $(B/I_X^r)_{\mathfrak q}$. This completes the construction.

Tensoring the resolution of $(B/I_X^r)_{\mathfrak q}$ constructed above with $A_{\mathfrak p}$ over $B_{\mathfrak q}$, we obtain a complex $0\to N_\ell\to\cdots\to N_0\to0$ of finitely generated free $A_{\mathfrak p}$-modules, some of which may be zero. By \eqref{eq:tor-local}, its homology in degree $i>0$ is $\Tor_i^B(B/I_X^r,A)_{\mathfrak p}$, which has finite length. By \eqref{eq:depthbound}, $\operatorname{depth}A_{\mathfrak p}\ge\ell$. Lemma~\ref{lem:acyclic} therefore gives $\Tor_i^B(B/I_X^r,A)_{\mathfrak p}=0$ for every $i>0$. This contradicts the choice of $\mathfrak p$ and proves Step~1.

\medskip
\noindent\emph{Step 2.} We deduce from Step~1 that the support of the component of $K/E$ of $T$-degree $r$ is contained in $\{\nn\}$. The ring $B[T_1,\ldots,T_u]/K_X$ is isomorphic to the Rees algebra of $I_X$, so its component of $T$-degree $r$ is isomorphic to $I_X^r$. Tensoring with $A$ over $B$ is right exact, and the image of $K_X\otimes_BA$ in $P$ is $E$. Therefore the component of $P/E$ of $T$-degree $r$ is isomorphic to $I_X^r\otimes_BA$. Since $P/K\cong\Rees_A(I)$, the component of $P/K$ of $T$-degree $r$ is isomorphic to $I^r$. Hence the component of $K/E$ of $T$-degree $r$ is isomorphic to the kernel of the natural surjection $I_X^r\otimes_BA\to I^r$. Tensoring $0\to I_X^r\to B\to B/I_X^r\to0$ with $A$ gives the exact sequence
\[
   0=\Tor_1^B(B,A)\longrightarrow\Tor_1^B(B/I_X^r,A)\longrightarrow I_X^r\otimes_BA\longrightarrow A,
\]
in which the last map has image $I^r$. Hence the kernel of $I_X^r\otimes_BA\to I^r$ is isomorphic to $\Tor_1^B(B/I_X^r,A)$, and so is the component of $K/E$ of $T$-degree $r$. By Step~1 the support of this module is contained in $\{\nn\}$. This proves Step~2.

\medskip
\noindent\emph{Step 3.} We show that the module $H^0_{\nn}(A/I^r)$ vanishes in degrees at least $mr$. Take a minimal graded free resolution of $B/I_X^r$ over $B$ and tensor it with $A$. This gives a complex $F_\bullet$ of finitely generated graded free $A$-modules with
\[
   H_0(F_\bullet)=A/I^r,\qquad H_i(F_\bullet)=\Tor_i^B(B/I_X^r,A)\quad(i>0).
\]
By Step~1 the modules $H_i(F_\bullet)$ with $i>0$ have finite length. The ideal $I_X^r$ is generated in degree $mr$, and its minimal resolution is linear \cite[Theorem~5.4]{ABW}, \cite[Theorem~3.1]{BCV}. Hence for $i\ge1$ the module $F_i$ is zero or a direct sum of copies of $A(-mr-i+1)$.

We apply a result of Kustin, Polini and Ulrich \cite[Proposition~3.6]{KPU} to the complex $F_\bullet$. Its two hypotheses are satisfied, since each nonzero $F_i$ is free and so has depth $d$, and since the modules $H_i(F_\bullet)$ with $i>0$ have finite length and hence dimension at most zero. It follows that $H^0_{\nn}(A/I^r)$ is a graded subquotient of $H^d_{\nn}(F_d)$.

Since $d\ge1$, the module $F_d$ is zero or a direct sum of copies of $A(-mr-d+1)$. The module $H^d_{\nn}(A)$ vanishes in degrees greater than $-d$. Hence $H^d_{\nn}(A(-mr-d+1))$ vanishes in every degree $e$ with $e-mr-d+1>-d$, that is, with $e\ge mr$. This proves Step~3.

\medskip
Step~2 gives the first hypothesis of Lemma~\ref{lem:sat}, and Step~3 gives the second one, even in degree $mr$. The lemma therefore gives $\ini_{\mm}(I_\Delta^r)=I^r$ for every $\Delta\in\mm^2S^{m\times n}$.
\end{proof}

\subsection{Failure at a fixed power}\label{sec:failure}

\begin{proposition}\label{prop:failure}
Suppose that \eqref{eq:heights} fails for some $j$ with $1\le j<m$. Then there exists $r_0\ge2$ such that for every $N\ge2$ some matrix $\Delta\in\mm^N S^{m\times n}$ with polynomial entries satisfies
\[
                         I^{r_0}\subsetneq\ini_{\mm}(I_\Delta^{r_0}).
\]
\end{proposition}

\begin{proof}
Fix $j$ with $1\le j<m$ for which \eqref{eq:heights} fails, and put $h=\hgt I_j^A(L)$. Then
\begin{equation}\label{eq:failed}
                         h<d\qquad\text{and}\qquad h\le(m-j+1)(n-m).
\end{equation}
Laplace expansion gives $0\ne I\subseteq I_j^A(L)$, so $h\ge1$, and \eqref{eq:failed} forces $n>m$. The proof has three steps. In Step~1 we choose a bihomogeneous element $F$ of the ideal $K\subseteq P=A[T_1,\ldots,T_u]$ of Rees equations that satisfies \eqref{eq:nonzero} below, and we take $r_0$ to be its $T$-degree. In Step~2 we construct $\Delta$ for a given $N$. In Step~3 we use Lemma~\ref{lem:lift} to show that $\ini_{\mm}(I_\Delta^{r_0})\ne I^{r_0}$.

\medskip
\noindent\emph{Step 1.} Let $\mathfrak p$ be a minimal prime of $I_j^A(L)$ of height $h$, and let $\kappa$ be the field of fractions of $A/\mathfrak p$. For $c\in A$ we denote by $\bar c$ its image in $\kappa$. Since $\mathfrak p$ is homogeneous and $h<d$, we have $\mathfrak p\ne\nn$, so $x_i\notin\mathfrak p$ for some $i$. Fix such an $i$, and put $p=(p_1,\ldots,p_d)\in\kappa^d$ with $p_l=\bar x_l/\bar x_i$. In particular $p_i=1$. If $c\in A$ is a form of degree $e$, then $c(p)=\bar x_i^{-e}\bar c$, so $c(p)=0$ if and only if $c\in\mathfrak p$.

Let $L(p)$ be the matrix obtained from $L$ by evaluating its entries at $p$, and let $s$ be its rank over $\kappa$. Since $I_j^A(L)\subseteq\mathfrak p$, all $j$-minors of $L(p)$ are zero, and so $s\le j-1<m$. If the rows and the columns of $L$ and of $\Delta$ are permuted in the same way, then $I$ and $I_\Delta$ do not change, and the maximal minors $g_1,\ldots,g_u$ of $L$ are permuted up to sign. The corresponding permutation of the variables $T_1,\ldots,T_u$ up to sign preserves the bigrading of $P$ and maps every set of bihomogeneous generators of $K$ to such a set for the permuted matrix. We may therefore assume that the minor $\delta$ of $L(p)$ formed by the first $s$ rows and the first $s$ columns is not zero, where $\delta=1$ if $s=0$. Let $Y$ be the matrix formed by the first $s$ rows of $L(p)$. Since $\delta\ne0$, the $s$ rows of $Y$ are linearly independent. As $L(p)$ has rank $s$, every row of $L(p)$ is a linear combination of the rows of $Y$.

Let $Z=(z_{\lambda\mu})$ be an $(m-s)\times(n-m)$ matrix of indeterminates over $\kappa$, and let $Q_1(Z),\ldots,Q_u(Z)\in\kappa[Z]$ be the maximal minors of the $m\times n$ matrix
\[
   \begin{pmatrix} & Y & \\ 0 & 1 & Z\end{pmatrix},
\]
where $0$ has $s$ columns, $1$ is the identity matrix of size $m-s$, and $Q_l(Z)$ is formed from the same columns as $g_l$. The minor formed from the first $m$ columns is $\delta$, and the minor formed from the columns $1,\ldots,m$ without $s+\lambda$, together with the column $m+\mu$, is $\pm\delta z_{\lambda\mu}$. In both cases the corresponding submatrix is block triangular.

For $H\in P$ we denote by $H(p,Q_1(Z),\ldots,Q_u(Z))$ the polynomial in $\kappa[Z]$ obtained from $H$ by substituting $p_l$ for $x_l$ and $Q_l(Z)$ for $T_l$ for every $l$. Fix a finite set of bihomogeneous generators of $K$. We show that one of them, say $F$, satisfies
\begin{equation}\label{eq:nonzero}
   F\bigl(p,Q_1(Z),\ldots,Q_u(Z)\bigr)\ne0 .
\end{equation}
Let $w$ be a further indeterminate, and let $\psi\colon P\to\kappa[Z,w]$ be the homomorphism of $k$-algebras with $\psi(x_l)=\bar x_l$ and $\psi(T_l)=wQ_l(Z)$. If $H\in P$ is bihomogeneous of degree $(a,r)$, then $\psi(H)=\bar x_i^{\,a}w^rH(p,Q_1(Z),\ldots,Q_u(Z))$. Suppose that \eqref{eq:nonzero} fails for all the chosen generators. Then $K\subseteq\ker\psi$. Since $I\subseteq I_j^A(L)\subseteq\mathfrak p$, we also have $I\subseteq\ker\psi$. Hence the image of $\psi$ is a quotient of $P/(K+IP)\cong\Rees_A(I)/I\Rees_A(I)$. The ring $\Rees_A(I)$ is a domain of dimension $d+1$ because $I\ne0$, so $\dim\Rees_A(I)/I\Rees_A(I)\le d$. Therefore the field of fractions of the image of $\psi$ has transcendence degree at most $d$ over $k$. On the other hand, this field contains $\kappa$, because $\psi$ maps $A$ onto $A/\mathfrak p$. It also contains $w\delta$ and the elements $\pm w\delta z_{\lambda\mu}$, which are images of variables $T_l$. Since $\delta$ is a nonzero element of $\kappa$, this field contains $w$ and all $z_{\lambda\mu}$. The transcendence degree of $\kappa$ over $k$ is $\dim A/\mathfrak p=d-h$, and $m-s\ge m-j+1$. By \eqref{eq:failed}, the transcendence degree of the field of fractions of the image of $\psi$ is therefore at least
\[
   (d-h)+1+(m-s)(n-m)\ \ge\ d-h+1+(m-j+1)(n-m)\ \ge\ d+1,
\]
a contradiction. This proves \eqref{eq:nonzero} for some generator $F$.

Fix such an $F$ and let $(a,r_0)$ be its degree. Then $r_0\ge1$, because $K$ contains no nonzero element of $T$-degree $0$. The choice of $F$ does not involve $N$, so $r_0$ does not depend on $N$.

\medskip
\noindent\emph{Step 2.} We first choose positive integers $e_{\lambda\mu}$ such that the substitution $z_{\lambda\mu}\mapsto t^{e_{\lambda\mu}}$ maps the polynomial in \eqref{eq:nonzero} to a nonzero polynomial $f(t)\in\kappa[t]$. Let $D\ge2$ be an integer larger than all exponents that occur in this polynomial, and let the $e_{\lambda\mu}$ be distinct powers of $D$. By uniqueness of base-$D$ expansions, the distinct monomials that occur in this polynomial are mapped to distinct powers of $t$, so $f(t)\ne0$.

Let $N\ge2$ be given. Choose an integer $q\ge N-1$ that is larger than the exponent of the highest power of $t$ dividing $f(t)$, and put
\[
   \Delta=\begin{pmatrix}0&0&0\\
   0&x_i^{\,q+1}\cdot1&\bigl(x_i^{\,q+1+e_{\lambda\mu}}\bigr)\end{pmatrix},
\]
where the blocks have $s$ and $m-s$ rows, and $s$, $m-s$ and $n-m$ columns. The entries of $\Delta$ are polynomials in $\mm^{q+1}\subseteq\mm^N$.

Consider the homomorphism $S\to\kappa[[t]]$ that sends $x_l$ to $tp_l$ for every $l$. It maps $\mm^e$ into $t^e\kappa[[t]]$ for every $e$. We write $c(tp)$ for the image of $c\in S$, and $\Phi(tp,T)$ for the polynomial obtained from $\Phi\in P_S$ by applying this homomorphism to its coefficients. Since $p_i=1$ and the entries of $L$ are linear forms, the first $s$ rows of $(L+\Delta)(tp)$ form the matrix $tY$, and the last $m-s$ rows are the sum of the corresponding rows of $tL(p)$ and of $t^{q+1}\begin{pmatrix}0&1&(t^{e_{\lambda\mu}})\end{pmatrix}$. The rows of $tL(p)$ are linear combinations of the rows of $tY$. Subtracting these combinations does not change the maximal minors, so $(L+\Delta)(tp)$ has the same maximal minors as
\[
   \begin{pmatrix} & tY & \\
   0 & t^{q+1}\cdot1 & \bigl(t^{q+1+e_{\lambda\mu}}\bigr)\end{pmatrix}.
\]
Let $g'_1,\ldots,g'_u$ be the maximal minors of $L+\Delta$, as in Section~\ref{sec:rees-equations}. Taking out the factor $t$ from each of the first $s$ rows and the factor $t^{q+1}$ from each of the other $m-s$ rows, we obtain
\begin{equation}\label{eq:arc-minors}
   g'_l(tp)=t^{m+q(m-s)}Q_l(t)\qquad(1\le l\le u),
\end{equation}
where $Q_l(t)\in\kappa[t]$ is the image of $Q_l(Z)$ under $z_{\lambda\mu}\mapsto t^{e_{\lambda\mu}}$. By the definition of $f(t)$ we have $F(p,Q_1(t),\ldots,Q_u(t))=f(t)$.

\medskip
\noindent\emph{Step 3.} Suppose that $\ini_{\mm}(I_\Delta^{r_0})=I^{r_0}$. Since $\Delta\in\mm^{q+1}S^{m\times n}$, Lemma~\ref{lem:lift} gives $G\in P_S$ of $T$-degree $r_0$ with $G(x,g')=0$ and $G-F\in\mm^{a+q}P_S$. We apply the homomorphism of Step~2 to $G(x,g')=0$. By \eqref{eq:arc-minors} and since $G$ has $T$-degree $r_0$,
\[
   0=t^{(m+q(m-s))r_0}\,G\bigl(tp,Q_1(t),\ldots,Q_u(t)\bigr),
\]
and so $G(tp,Q_1(t),\ldots,Q_u(t))=0$. Since the coefficients of $F$ are forms of degree $a$, we have $F(tp,Q_1(t),\ldots,Q_u(t))=t^af(t)$. The coefficients of $G-F$ lie in $\mm^{a+q}$, so $t^{a+q}$ divides
\[
   G\bigl(tp,Q_1(t),\ldots,Q_u(t)\bigr)-F\bigl(tp,Q_1(t),\ldots,Q_u(t)\bigr)=-t^af(t),
\]
that is, $t^q$ divides $f(t)$. This contradicts the choice of $q$. Hence $\ini_{\mm}(I_\Delta^{r_0})\ne I^{r_0}$, and $I^{r_0}\subsetneq\ini_{\mm}(I_\Delta^{r_0})$ by \eqref{eq:easy-inclusion}. As $r_0\ge1$ and equality holds for the first power by Lemma~\ref{lem:first}, we have $r_0\ge2$.
\end{proof}

\begin{proof}[Proof of Theorem~\ref{thm:main}]
The last statement of the theorem is Proposition~\ref{prop:failure}. It remains to prove the equivalence of the three conditions.

Assume \textup{(iii)}, let $r\ge1$, and put $b=\max\{r,m\}$. For $1\le j<m$ we have $m-j+1\le m\le b$, so $\min\{b,m-j+1\}=m-j+1$ and \eqref{eq:fixedheights} is the same condition as \eqref{eq:heights}. Proposition~\ref{prop:prescribed} gives $\ini_{\mm}(I_\Delta^r)=I^r$ for every $\Delta\in\mm^2S^{m\times n}$. Since $r$ was arbitrary, this proves \textup{(ii)}. Taking $N=2$, we see that \textup{(ii)} implies \textup{(i)}.

Finally, suppose that \textup{(iii)} fails, and let $r_0$ be as in Proposition~\ref{prop:failure}. For every $N\ge2$ there is a matrix $\Delta$ with entries in $\mm^N$ such that $\ini_{\mm}(I_\Delta^{r_0})\ne I^{r_0}$. Hence no $N$ satisfies \textup{(i)}. This shows that \textup{(i)} implies \textup{(iii)}.
\end{proof}

\subsection{A finite test for a given perturbation}

If the height bounds \eqref{eq:heights} fail, then Theorem~\ref{thm:main} does not decide whether \eqref{eq:stability} holds for all $r$ for a given matrix $\Delta$. The next proposition shows that it suffices to verify \eqref{eq:stability} for finitely many exponents, and it also gives an upper bound for the exponent $r_0$.

\begin{proposition}\label{prop:finite-test}
Let $F_1,\ldots,F_\ell$ be nonzero bihomogeneous generators of the ideal $K$ of Rees equations, let $(a_i,r_i)$ be the degree of $F_i$, and set $b_K=\max\{1,r_1,\ldots,r_\ell\}$.
\begin{enumerate}
\item[\textup{(a)}] Let $\Delta\in\mm^2S^{m\times n}$. If $\ini_{\mm}(I_\Delta^r)=I^r$ for $1\le r\le b_K$, then this equality holds for all $r\ge1$.
\item[\textup{(b)}] If \eqref{eq:heights} fails for some $j$ with $1\le j<m$, then the exponent $r_0$ in Theorem~\ref{thm:main} can be chosen such that $2\le r_0\le b_K$.
\end{enumerate}
\end{proposition}

\begin{proof}
(a) Since $K$ contains no nonzero element of $T$-degree $0$, we have $1\le r_i\le b_K$ for every $i$. Hence Lemma~\ref{lem:lift} with $q=1$ gives a lift $G_i$ of each $F_i$. Let $F\in K$ be bihomogeneous of degree $(a,r)$ with $r\ge1$. Write $F=\sum_ic_iF_i$, where each $c_i\in P$ is zero or bihomogeneous of degree $(a-a_i,r-r_i)$, and put $G=\sum_ic_iG_i$. Then $G$ has $T$-degree $r$ and $G(x,g')=0$. Since $G_i-F_i\in\mm^{a_i+1}P_S$, we have $G-F=\sum_ic_i(G_i-F_i)\in\mm^{a+1}P_S$. Thus $G$ is a lift of $F$, and so every bihomogeneous element of $K$ of $T$-degree at least one has a lift. Lemma~\ref{lem:cancel} with $c=0$ gives $\ini_{\mm}(I_\Delta^r)\subseteq I^r$ for every $r\ge1$, and equality follows from \eqref{eq:easy-inclusion}.

(b) In the proof of Proposition~\ref{prop:failure} the exponent $r_0$ is the $T$-degree of an element chosen from an arbitrary finite set of bihomogeneous generators of $K$. We can therefore choose this element among $F_1,\ldots,F_\ell$, and then $2\le r_0\le b_K$.
\end{proof}

\section{Consequences and examples}\label{sec:reductions}

In this section we compare the Rees algebras, the special fiber rings and the reductions of $I_\Delta$ and $I$ when the equivalent conditions of Theorem~\ref{thm:main} hold. We then give two examples in which these conditions fail.

For $\Delta\in\mm^2 S^{m\times n}$, the special fiber rings of $I_\Delta$ and $I$ are
\[
              \Fib_S(I_\Delta)=\bigoplus_{r\ge0}I_\Delta^r/\mm I_\Delta^r,
              \qquad
              \Fib_A(I)=\bigoplus_{r\ge0}I^r/\nn I^r.
\]
Since $I^r$ is generated in degree $mr$, the ideal $\nn I^r$ is the part of $I^r$ in degrees greater than $mr$. The degree-$r$ part of $\Fib_A(I)$ is therefore canonically $(I^r)_{mr}$. We grade $\Rees_A(I)$ by declaring $(I^r)_{mr+a}v^r$ to have bidegree $(a,r)$.

\begin{corollary}\label{cor:rees}
Assume the equivalent conditions of Theorem~\ref{thm:main} and fix $\Delta\in\mm^2 S^{m\times n}$. There are natural isomorphisms
\[
 \gr_{\mm\Rees_S(I_\Delta)}\Rees_S(I_\Delta)\cong\Rees_A(I)
 \qquad\text{and}\qquad
 \Fib_S(I_\Delta)\cong\Fib_A(I),
\]
where the first one respects the bigrading of $\Rees_A(I)$ defined above. In particular, for every $r\ge1$ the ideals $I_\Delta^r$ and $I^rA_{\nn}$ have the same minimal number of generators, and the analytic spreads of $I_\Delta$ and $IA_{\nn}$ are equal. Moreover, each $S/I_\Delta^r$ has the same Hilbert--Samuel function as $A_{\nn}/I^r A_{\nn}$.
\end{corollary}

\begin{proof}
As in Section~\ref{sec:rees-equations}, let $g_1,\ldots,g_u$ and $g'_1,\ldots,g'_u$ be the maximal minors of $L$ and of $L+\Delta$. We first show that
\begin{equation}\label{eq:intersection}
                     I_\Delta^r\cap\mm^{mr+a}=\mm^aI_\Delta^r\qquad(r,a\ge0).
\end{equation}
For $r=0$ both sides are $\mm^a$. Let $r\ge1$. The inclusion $\supseteq$ holds because $I_\Delta^r\subseteq\mm^{mr}$. Conversely, let $0\ne f\in I_\Delta^r\cap\mm^{mr+a}$ and let $e\ge mr+a$ be its order. By Theorem~\ref{thm:main}, $\ini_{\mm}(f)$ is a form of degree $e$ in $I^r$, so $\ini_{\mm}(f)=\sum_{|\alpha|=r}c_\alpha g^\alpha$, where each $c_\alpha\in A$ is a form of degree $e-mr\ge a$. By \eqref{eq:congruence}, the element $\sum_\alpha c_\alpha g'^\alpha$ is congruent to $\ini_{\mm}(f)$ modulo $\mm^{e+1}$. Hence $f-\sum_\alpha c_\alpha g'^\alpha$ is an element of $I_\Delta^r$ of order greater than $e$, or is zero. Repeat the argument with this difference. The degrees of the coefficients used at successive steps increase strictly, so for each of the finitely many $\alpha$ the coefficients of $g'^\alpha$ add up to a convergent series $s_\alpha\in\mm^a$. The orders of the successive differences tend to infinity, and hence $f=\sum_\alpha s_\alpha g'^\alpha\in\mm^aI_\Delta^r$. This proves \eqref{eq:intersection}.

The component of $\gr_{\mm\Rees_S(I_\Delta)}\Rees_S(I_\Delta)$ in bidegree $(a,r)$ is $\mm^aI_\Delta^r/\mm^{a+1}I_\Delta^r$. By \eqref{eq:intersection} it equals
\[
      \bigl(I_\Delta^r\cap\mm^{mr+a}\bigr)/\bigl(I_\Delta^r\cap\mm^{mr+a+1}\bigr).
\]
This quotient embeds in $\mm^{mr+a}/\mm^{mr+a+1}=A_{mr+a}$. Its image consists of zero and the initial forms of the elements of $I_\Delta^r$ of order $mr+a$, which is the degree-$(mr+a)$ component of $\ini_{\mm}(I_\Delta^r)=I^r$. We obtain isomorphisms
\begin{equation}\label{eq:pieces}
                       \mm^aI_\Delta^r/\mm^{a+1}I_\Delta^r\ \cong\ (I^r)_{mr+a}.
\end{equation}
The product of the classes of $f\in\mm^aI_\Delta^r$ and $f'\in\mm^{a'}I_\Delta^{r'}$ is the class of $ff'$ in bidegree $(a+a',r+r')$. Under \eqref{eq:pieces} it corresponds to the product in $A$ of the classes of $f$ and $f'$ in $A_{mr+a}$ and $A_{mr'+a'}$. The isomorphisms \eqref{eq:pieces} are therefore compatible with multiplication, and together they give the first isomorphism of the corollary.

The components with $a=0$ form the subring $\Fib_S(I_\Delta)$ on the left and $\bigoplus_r(I^r)_{mr}=\Fib_A(I)$ on the right, which gives the second isomorphism. Since $I^r/\nn I^r$ is annihilated by $\nn$, it does not change under localization at $\nn$, and $\Fib_A(I)$ is also the special fiber ring of $IA_{\nn}$. By Nakayama's lemma the minimal numbers of generators of $I_\Delta^r$ and $I^rA_{\nn}$ are the dimensions over $k$ of the degree-$r$ components of the two special fiber rings, so they are equal. The analytic spreads are the Krull dimensions of these rings, so they are equal as well.

Finally, $\gr_{\mm}(S/I_\Delta^r)\cong A/\ini_{\mm}(I_\Delta^r)=A/I^r$. Since $I^r$ is homogeneous, the associated graded ring of $A_{\nn}/I^rA_{\nn}$ is also $A/I^r$. The two local rings therefore have the same Hilbert--Samuel function.
\end{proof}

We keep the assumptions of Corollary~\ref{cor:rees}. An ideal $Q\subseteq I_\Delta$ is a reduction of $I_\Delta$ if $I_\Delta^{s+1}=QI_\Delta^s$ for some $s\ge0$ \cite{NR}. The least such $s$ is called the reduction number of $I_\Delta$ with respect to $Q$ and is denoted by $r_Q(I_\Delta)$. For an ideal $Q\subseteq I_\Delta$, let $U_Q$ be the image of $Q$ in $I_\Delta/\mm I_\Delta$. Corollary~\ref{cor:rees} identifies $I_\Delta/\mm I_\Delta$ with the degree-$m$ part $(I)_m$ of $I$. Under this identification, the class of $f\in I_\Delta$ corresponds to the homogeneous component of degree $m$ of $f$. Let $V_Q\subseteq(I)_m$ be the subspace corresponding to $U_Q$, and write $J_Q=AV_Q\subseteq I$. Thus $J_Q$ is generated by the homogeneous components of degree $m$ of the elements of $Q$, as in the introduction. Reductions of $I$ and their reduction numbers are defined in the same way as for $I_\Delta$.

\begin{corollary}\label{cor:reduction}
In the setting of Corollary~\ref{cor:rees}, for every ideal $Q\subseteq I_\Delta$ and $s\ge0$,
\[
                      I_\Delta^{s+1}=QI_\Delta^s\quad\Longleftrightarrow\quad
                      I^{s+1}=J_QI^s.
\]
In particular $Q$ is a reduction of $I_\Delta$ if and only if $J_Q$ is a reduction of $I$, and in this case $r_Q(I_\Delta)=r_{J_Q}(I)$. Every homogeneous reduction of $I$ generated in degree $m$ is equal to $J_Q$ for some reduction $Q$ of $I_\Delta$. The assignment $Q\mapsto J_Q$ maps the set of minimal reductions of $I_\Delta$ onto the set of minimal elements among the homogeneous reductions of $I$ generated in degree $m$.
\end{corollary}

\begin{proof}
We first prove the equivalence. We have $QI_\Delta^s\subseteq I_\Delta^{s+1}$. By Nakayama's lemma, equality holds if and only if $QI_\Delta^s$ maps onto $I_\Delta^{s+1}/\mm I_\Delta^{s+1}=(\Fib_S(I_\Delta))_{s+1}$. The image of $QI_\Delta^s$ in this space is the product $U_Q(\Fib_S(I_\Delta))_s$. Thus $I_\Delta^{s+1}=QI_\Delta^s$ is equivalent to
\[
              (\Fib_S(I_\Delta))_{s+1}=U_Q(\Fib_S(I_\Delta))_s.
\]
The isomorphism of graded rings $\Fib_S(I_\Delta)\cong\Fib_A(I)$ carries this equality to $(I^{s+1})_{m(s+1)}=V_Q (I^s)_{ms}$. The right-hand side is the degree-$m(s+1)$ component of $J_QI^s$. Both $I^{s+1}$ and $J_QI^s$ are generated in degree $m(s+1)$, so they are equal if and only if their components in this degree are equal. This proves the equivalence. The statements about reductions and reduction numbers follow at once.

Next we show that every homogeneous reduction $J$ of $I$ generated in degree $m$ is of the form $J_Q$ for some reduction $Q$ of $I_\Delta$. Given such a $J$, choose a basis of $J_m\subseteq(I)_m$, choose elements of $I_\Delta$ whose images under $I_\Delta/\mm I_\Delta\cong(I)_m$ form this basis, and let $Q$ be the ideal generated by these elements. Then $V_Q=J_m$, so $J_Q=AJ_m=J$, and $Q$ is a reduction of $I_\Delta$ by the equivalence. We say that $Q$ is obtained from a basis of $J_m$.

We turn to minimal reductions. Let $Q$ be a minimal reduction of $I_\Delta$, and let $J\subseteq J_Q$ be a homogeneous reduction of $I$ generated in degree $m$. Then $J_m\subseteq V_Q$, so each element of a basis of $J_m$ is the image of an element of $Q$. Choosing such elements in $Q$, we obtain a reduction $Q'\subseteq Q$ of $I_\Delta$ with $J_{Q'}=J$. Minimality of $Q$ gives $Q'=Q$, and hence $J=J_Q$. Thus $J_Q$ is minimal among the homogeneous reductions of $I$ generated in degree $m$.

Conversely, let $J$ be minimal among the homogeneous reductions of $I$ generated in degree $m$, and let $Q$ be obtained from a basis of $J_m$ as above. We show that $Q$ is a minimal reduction. The map $Q/\mm Q\to I_\Delta/\mm I_\Delta$ is injective, because it sends the classes of the chosen generators, which span $Q/\mm Q$, to linearly independent elements. Let $Q'\subseteq Q$ be a reduction of $I_\Delta$. Then $J_{Q'}$ is a homogeneous reduction of $I$ generated in degree $m$ and contained in $J_Q=J$. By minimality of $J$ we have $J_{Q'}=J$, so $Q'$ and $Q$ have the same image in $I_\Delta/\mm I_\Delta$. By the injectivity just proved, $Q'$ maps onto $Q/\mm Q$, that is, $Q=Q'+\mm Q$. Nakayama's lemma gives $Q'=Q$. Hence $Q$ is a minimal reduction of $I_\Delta$ with $J_Q=J$, and the assignment $Q\mapsto J_Q$ is onto, as claimed.
\end{proof}

\begin{example}\label{ex:failure}
This example shows that \eqref{eq:stability} can fail even if all powers of $I$ have linear resolutions and the Rees algebra of $I$ is Cohen--Macaulay. Let $L$ be the $2\times3$ matrix over $A=k[x,y,z]$ of Example~\ref{ex:strict}.
Here $m=2$, $n=3$ and $d=3$. The maximal minors are $x^2$, $xy$ and $y^2$, so $I=I_2^A(L)=(x,y)^2$ has expected height $2$. All its powers have linear resolutions, since $I^r=(x,y)^{2r}$. Condition \textup{(iii)} of Theorem~\ref{thm:main} fails because $I_1^A(L)=(x,y)$ has height $2$, whereas \eqref{eq:heights} with $j=1$ requires height at least $\min\{3,2\cdot1+1\}=3$.

For $N\ge2$ let $\Delta$ be the matrix with the entry $z^N$ in the upper right corner and zeros elsewhere. By Example~\ref{ex:strict}, the element $x^3z^N$ belongs to $I_\Delta^2$ but not to $I^2$. It is a monomial, so it is its own initial form. Thus $I^2\subsetneq\ini_{\mm}(I_\Delta^2)$ for every $N\ge2$. Lemma~\ref{lem:first} shows that the square is the first power at which failure occurs. The Rees algebra and the special fiber ring of $I$ are Cohen--Macaulay and Koszul by the theorem of Ramkumar and Sammartano \cite[Theorem~1.1]{RS} on ideals of maximal minors of two-row linear matrices.
\end{example}

\begin{example}\label{ex:cyclic}
For every $m\ge2$ we give a matrix $L$ such that \eqref{eq:stability} holds for all $r\le m-1$ and all $\Delta\in\mm^2S^{m\times n}$, but fails for $r=m$ and some matrices $\Delta$ of arbitrarily large order.

Fix $m\ge2$ and let $A=k[x_1,\ldots,x_m,z]$, so that $d=m+1$. Put $x_{m+1}=x_1$ for the cyclic indexing below. Let $L$ be the $m\times(m+1)$ matrix
\[
 L=\begin{pmatrix}
 x_1&&&&-x_2\\
 &x_2&&&-x_3\\
 &&\ddots&&\vdots\\
 &&&x_m&-x_1
 \end{pmatrix},
\]
whose $i$th row has the entry $x_i$ in column $i$, the entry $-x_{i+1}$ in the last column, and zeros elsewhere.

We first compute the heights of the ideals of minors. Heights do not change when $k$ is replaced by its algebraic closure, so for this computation we assume that $k$ is algebraically closed. Consider a point of $k^{m+1}$ at which exactly $t$ of the coordinates $x_1,\ldots,x_m$ are nonzero. If $t=0$ the matrix is zero, and if $t=m$ its rank is $m$. Let $1\le t<m$. The $t$ rows with $x_i\ne0$ are linearly independent, already in the first $m$ columns. The other rows have $x_i=0$ and are supported in the last column. At least one of them is nonzero, because going around the cycle we find an index $i$ with $x_i=0$ and $x_{i+1}\ne0$. The rows with $x_i=0$ thus span exactly the line generated by the last coordinate vector. This line meets the span of the $t$ independent rows only in zero, since a nonzero combination of those rows has a nonzero entry in the first $m$ columns. The rank is therefore $t+1$.

All $j$-minors vanish at the point if and only if the rank is at most $j-1$. For $j=1$ this means $t=0$. For $2\le j\le m$ it means $t\le j-2$, that is, at least $m-j+2$ of the coordinates $x_1,\ldots,x_m$ vanish. The zero set is then a union of linear subspaces of codimension $m-j+2$. It follows that
\[
 \hgt I_1^A(L)=m,\qquad \hgt I_j^A(L)=m-j+2\quad(2\le j\le m).
\]
In particular the ideal of maximal minors has expected height two.

Next we apply Proposition~\ref{prop:prescribed}. Here $n-m=1$. Take $b=m-1$ in \eqref{eq:fixedheights}. For $j=1$ the right-hand side is $\min\{m+1,1+(m-1)\}=m$. For $2\le j<m$ it is $\min\{m+1,1+(m-j+1)\}=m-j+2$. In both cases it equals $\hgt I_j^A(L)$, so \eqref{eq:stability} holds for $1\le r\le m-1$ and every $\Delta\in\mm^2S^{m\times n}$ by Proposition~\ref{prop:prescribed}. On the other hand, \eqref{eq:heights} fails for $j=1$, since its right-hand side is $m+1$.

For $r=m$, however, \eqref{eq:stability} fails for some perturbations of arbitrarily large order. For any $N\ge2$, replace the first diagonal entry by $x_1+z^N$, and leave the entry $-x_1$ in the last column unchanged. Write $a_1=x_1+z^N$ and $a_i=x_i$ for $i>1$, and let $\pi'=\prod_{i=1}^m a_i$ and $\pi=\prod_{i=1}^m x_i$. Deleting the last column gives the minor $g'_0=\pi'$. After deleting column $i$ with $1\le i\le m$, the only nonzero entry in row $i$ is $-x_{i+1}$, and expansion along this row gives, up to sign, the minor $g'_i=x_{i+1}\prod_{j\ne i}a_j$. In the product $\prod_{i=1}^mg'_i$ the factors $x_{i+1}$ contribute $\pi$, and each $a_j$ occurs $m-1$ times. Hence $\prod_{i=1}^mg'_i=\pi(\pi')^{m-1}$. Moreover $\pi-\pi'=(x_1-a_1)\prod_{i=2}^mx_i=-z^N\prod_{i=2}^mx_i$. Thus
\[
 \prod_{i=1}^m g'_i-(g'_0)^m=(\pi')^{m-1}(\pi-\pi')
 =-z^N(\pi')^{m-1}\prod_{i=2}^m x_i
 \in I_\Delta^m.
\]
Since $N\ge2$, the initial form of $a_1$ is $x_1$ and that of $\pi'$ is $\pi$. The initial form of the displayed element is therefore $-z^N\pi^{m-1}\prod_{i=2}^m x_i$. Its degree in $x_1,\ldots,x_m$ is $m(m-1)+(m-1)=m^2-1$. On the other hand, setting $z=0$ in the formulas above shows that $I$ is generated by the monomials $\pi$ and $x_{i+1}\prod_{j\ne i}x_j$, which have degree $m$ in $x_1,\ldots,x_m$ and do not involve $z$. Every monomial in $I^m$ therefore has degree at least $m^2$ in $x_1,\ldots,x_m$. Hence $I^m\subsetneq\ini_{\mm}(I_\Delta^m)$ for every $N\ge2$.
\end{example}

\section*{Declaration of generative AI and AI-assisted technologies}

The author used OpenAI's ChatGPT and Anthropic's Claude to assist in developing and checking selected proof techniques, including the dimension count and the construction of the perturbations in Section~\ref{sec:failure} and the cancellation argument for Rees equations, to construct and check the family of matrices in Example~\ref{ex:cyclic}, to locate and cross-check references, and to improve the exposition, language and notation. The author independently verified the mathematical arguments and references, reviewed and edited the AI-assisted material, and takes full responsibility for the article.

\end{document}